\documentclass[11pt]{article}
\usepackage[T1]{fontenc}
\usepackage{lmodern,amsmath,amssymb,amsthm}
\usepackage[margin=1in,letterpaper]{geometry}
\usepackage[hyperfootnotes=false,colorlinks=true,linkcolor=blue,citecolor=blue]{hyperref}
\newcommand{\C}{\mathbb C}
\newcommand{\tr}{\operatorname{tr}}
\newcommand{\Hom}{\operatorname{Hom}}
\newcommand{\Sp}{\operatorname{Sp}}
\newcommand{\End}{\operatorname{End}}
\newcommand{\SL}{\operatorname{SL}}

\newcommand{\g}{\mathfrak g}
\newcommand{\p}{\mathfrak p}
\newcommand{\kk}{\mathfrak k}
\newcommand{\h}{\mathfrak h}
\newcommand{\M}{\mathcal M}
\newcommand{\one}{\mathbf1}

\newcommand{\SO}{\operatorname{SO}}
\newcommand{\gr}{\operatorname{gr}}
\newcommand{\pr}{\operatorname{pr}}
\newcommand{\R}{\mathbb R}
\hypersetup{pdfauthor={Gordan Savin},pdftitle={Howe duality for the split real SL3 pairs in E6, E7 and E8},urlcolor=blue}
\newcommand{\s}{\mathfrak s}
\newcommand{\e}{\mathfrak e}
\newcommand{\A}{\mathcal A}
\newcommand{\B}{\mathcal B}
\newtheorem{thm}{Theorem}[section]
\newtheorem{lemma}[thm]{Lemma}
\newtheorem{prop}[thm]{Proposition}
\numberwithin{equation}{section}
\title{Howe duality for the split real $\mathrm{SL}_3$ pairs\\
in $E_6$, $E_7$ and $E_8$}
\author{Gordan Savin}\date{}
\begin{document}
\maketitle
\begin{abstract}
We determine the irreducible quotients of the spherical minimal
representation of a split real group of type $E_6$, $E_7$ or $E_8$
restricted to $\mathrm{SL}_3$ and its centralizer. Each pair occurs with multiplicity one. 
The correspondence is one-to-one in the first two cases and has
exactly two exceptional fibers in the third. A joint linear section
gives the matching compact types. Its projectivization is a Segre
product in all three cases. In type $E_8$ a $42$ dimensional nil radical at the
vertex changes the spherical argument. We determine the exceptional
fibers by localizing at the center of $U(\mathfrak{sl}_3)$.
\end{abstract}
\begingroup
\renewcommand{\thefootnote}{}
\footnotetext{\textit{2020 Mathematics Subject Classification.}
Primary 22E47; Secondary 11F27, 14M15.}
\endgroup

\section{Introduction}
Let $\Pi$ be the spherical minimal representation of a split real
group of type $E_n$. We consider the regular dual pairs
\[
\begin{array}{c|ccc}
 & E_6&E_7&E_8\\ \hline
 G_1&\mathrm{SL}_3&\mathrm{SL}_3&\mathrm{SL}_3\\
 G_2&\mathrm{SL}_3\times\mathrm{SL}_3&\mathrm{SL}_6&E_6 .
\end{array}
\]
All groups are split. We use the connected groups up to central
isogeny, pulling back to the indicated factors. Representations
are Harish--Chandra modules, and maps intertwine both the Lie
algebra and the compact group. For irreducibles $\pi,\rho$ of
$G_1,G_2$ write $\pi\leftrightarrow\rho$ if
$\Hom_{G_1\times G_2}(\Pi,\pi\boxtimes\rho)\ne0$.
Write $\pi\boxtimes\Theta_2(\pi)$ for the maximal $\pi$-isotypic
quotient and $\Theta_1(\rho)\boxtimes\rho$ for its analogue.

\begin{thm}\label{howe}
The big lifts have finite length. Every irreducible $\pi$ of $G_1$
occurs, and each occurring pair has multiplicity one. For $E_6$
and $E_7$ the relation is a bijection onto the occurring
representations of $G_2$. For $E_8$ its only fibers of size
greater than one are
\[
 \one\longleftrightarrow\{L_0,L_1\},\qquad
 \{\pi_+,\pi_-\}\longleftrightarrow\mu .
\]
Here $L_0$ is spherical, $L_1$ is nonspherical and generated by
the $42$ dimensional $K_2$-type, and $\mu$ is the spherical minimal
representation of split $E_6$. The $\pi_\pm$ are the normalized
inductions of $|\det|^{\pm9/2}$ from the $(2,1)$ parabolic.
The pair $\{L_0,L_1\}$ is the Arthur packet for $E_6(a_3)$
with trivial Weil part (Proposition~\ref{packet}).
\end{thm}

The theorem concerns irreducible quotients. In the nonarchimedean
case Baki\'c, Gan and Savin \cite{BGS} found the same two exceptional
configurations in $E_8$. We prove exhaustiveness over $\R$ by
following compact types in both directions, as in \cite{Ping,Long}.
The role of joint harmonics in classical duality \cite{Howe}
is played here by a quotient of the associated graded module.
Its ordinary summands are indexed by $d\ge0$. At a first surviving
index the same copy generates the two isotypic components under the
opposite enveloping algebras. This gives uniqueness even when the
compact types have multiplicity greater than one.

For $E_8$ there is one additional summand. We show that it can be
omitted from the triangular inclusions for every $d>0$. At index
zero we adapt the localization argument of \cite{PF}. At a fixed
$\mathrm{SL}_3$ infinitesimal character the spherical generator
suffices except at the trivial representation. Comparing different
characters instead, we find that the $E_6$ center identifies
exactly two points of the parameter plane. By passing to the
pair with compact $E_6$ in quaternionic $E_8$, we identify the
matching of centers with the action of the center on invariant
differential operators for $E_{6(-26)}/F_4$.

\paragraph{Acknowledgments.}
I thank Wee Teck Gan for a discussion on the exceptional fibers. I gratefully
acknowledge support from the Simons Foundation through gift No.~946504,
and thank the University of Utah for providing access to OpenAI.
This paper was written with the help of ChatGPT-6.3. 
We used the tables of the Atlas of Lie Groups and Representations
\cite{Blocks,Cells} to identify the Arthur packet of the two irreducible
quotients of $\Theta_2(\one)$ in the exceptional fiber over the trivial
representation of $\SL_3(\R)$.

\section{Compact models and the joint section}\label{joint}
Use complexified Lie algebras and compact groups. Write
$\g_i=\kk_i\oplus\p_i$, $U_i=U(\g_i)$, $A=\p_1$, $B=\p_2$.
Let $W=\C^2$, $K_1=\SL(W)$, $T=S^2W$ with its invariant symmetric
form. The compact groups below are convenient covers. In the first
row $V$ is orthogonal, in the last symplectic. Put $U=W\otimes V$.
The compact model of the ambient group and its noncompact space
$\p$ are as follows. A subscript zero denotes the trace-free or
primitive part.
\[
\begin{array}{c|ccccl}
 &\dim V& K_{\rm amb}&\p&K_2&J\\ \hline
 E_6&4&\Sp(U)&\Lambda^4_0 U&\SO(V)& S^2_0 V\\
 E_7&4&\SL(U)&\Lambda^4 U&\SL(V)& \mathfrak{sl}(V)\\
 E_8&8&\mathrm{Spin}(U)&\Delta_+&\Sp(V)&\Lambda^2_0 V
\end{array}
\]
In each case
\[
 \p=A\oplus B\oplus C,\qquad
 A=S^4W=S^2_0T,\qquad C=T\otimes J .
\]
The three $B$'s are $(5,1)\oplus(1,5)$ on the two $\SL_2$
covers of $\SO_4$, $S_{(2,2)}V$ and $\Lambda^4_0V$, respectively.
These assertions follow from exterior Cauchy and primitive
decomposition, using $\Delta_+=\Lambda^{\rm even}V$ with the
Lefschetz $\SL_2$ in the last case.

To recall the embeddings, the complement of $\g_1+\g_2$ in the
ambient Lie algebra is $(\mathbf3\otimes J)\oplus
(\mathbf3^*\otimes J^*)$, using the norm representation of $G_2$
(up to duality) on the split rank-three Jordan algebra of dimension
$9,15,27$ \cite{BGS,Li}. The Cartan involution exchanges the two
summands, so the ambient compact algebra restricts as
$\kk_1+\kk_2+(T\otimes J)$. This also recovers the tensor model.
Indeed $S^2U$, $\mathfrak{sl}(U)$ or $\Lambda^2U$, respectively,
has only trivial and $T$ types for $K_1$. Hence $U$ is a sum of
copies of $W$. In the exterior case the only other nontrivial
possibility $T\oplus\one^{13}$ gives just fourteen copies of $T$
instead of twenty-eight. The centralizer on the multiplicity space
is the indicated classical algebra by dimension. The compact
central kernels are understood throughout. In particular $-I_W$
acts trivially on $\p$, and the $\tau_d=S^{2d}W$ exhaust the
compact types of $\mathrm{SL}_3(\R)$.

The ambient compact spectrum of $\Pi$ consists of the Cartan
powers of $\p$, once each \cite{BK,Tamori}. Filter by degree.
The maps to successive powers are nonzero by irreducibility
and the highest weight bound. Thus $R=\gr\Pi$ is the coordinate
ring of the highest weight cone in $\p^*$ with Cartan multiplication.
The three projective varieties are $\mathrm{LGr}(4,8)$,
$\mathrm{Gr}(4,8)$ and a component of $\mathrm{OGr}(8,16)$ in
its spin embedding. Identify compact modules with their duals.

\subsection{The statement}
Let $\mathcal N\subset J$ be the highest weight cone. Its points are
\[
 vv^t,\ (v,v)=0;\qquad v\phi,\ \phi(v)=0;\qquad
 v\wedge w,\ \omega(v,w)=0,
\]
respectively. In the last case $\omega$ is the symplectic form.
Let $\sigma_d$ be the $d$th Cartan power of $J$. Its highest weight
is $(2d,2d)$ on the two $\SL_2$'s, $d(\omega_1+\omega_3)$ on
$\SL_4$, or $d\omega_2$ on $\Sp_8$. Let $X$ be the cone of
$w^2\otimes Y$ for $w\in W$, $Y\in\mathcal N$. Then
$\C[X]_d=\tau_d\boxtimes\sigma_d$.

\begin{prop}\label{section}
The joint quotient $H=R/(A+B)$ maps onto $\C[X]$. For $E_6,E_7$
this is an isomorphism. For $E_8$ its kernel is the $42$ dimensional nil radical
$\one\boxtimes B$ in degree two, killed by $H_{>0}$.
\end{prop}
\begin{proof}
First $X$ lies on the ambient cone. In the ordinary Grassmannian
case, for $Y=v\phi$ take the plane
$w\otimes\ker\phi+w'\otimes\C v$, where $w,w'$ form a basis.
Its wedge in $\Lambda^3V\otimes V$ gives the trace-free matrix
$v\phi$ of extreme $T$-weight. For $\phi=v^t$ the plane is
Lagrangian. In the spin model a decomposable primitive bivector
is a pure spinor of extreme $T$-weight. This proves the surjection.

Write the mixed coordinate as $M=\sum e_i\otimes M_i$ in an
oriented orthonormal basis of $T$. Use the matrix models of $J$
in the table, identifying bivectors with symplectically self-adjoint
endomorphisms. Denote the trace pairing by $(\, ,\,)$, allowing
a common scale, and put $c(Y)=\sum (M_i,Y)e_i$. We first obtain
equations on $H$ by taking two infinitesimal variations of the
ambient coordinate $p$ and pairing them. For ambient compact
Lie algebra elements $D,D'$ one has
\[
                  \langle Dp,D'p\rangle=0
\]
on the cone. In the Grassmannian case each variation retains three
of the four factors, and the pairing is wedge product. In the spin
case check at $p=1$, where both variations have exterior degrees
zero and two and cannot pair to degree eight. Use transitivity.
We form these quadrics before setting coordinates equal to zero.

\smallskip\noindent\emph{The Grassmannians.}
In the ordinary case set just $B=0$ for now. The $M_i$ commute
in $R$ since on the dense chart of graphs of diagonalizable matrices
the diagonal torus fixes the graph vector in an eigenbasis and
therefore fixes all three matrices. Variations by $Y,Z\in
\mathfrak{sl}(V)$ give $\sum_i\tr([Y,M_i][Z,M_i])=0$, hence
$\sum_i[M_i,[Z,M_i]]=0$ for all endomorphisms $Z$. Under
$L\otimes N\mapsto (Z\mapsto LZN)$ its projection to $J\otimes J$ is $2\sum M_i\otimes M_i=0$. Thus all column scalar products
vanish. Pairing $p$ with itself now gives $\tr Q^2=0$, where
$Q$ is the $A$ coordinate viewed as a symmetric traceless matrix.
Identify $\mathfrak{sl}(W)$ with $T$ so that $h\in T$ acts by
a multiple of $v\mapsto h\times v$ on $T$. For $Z\in J$ the $C$-projection
of $(Z\otimes h)p$ modulo $B$ has the form
\[
 a\,Qh\otimes Z+
 b\sum_j(h\times e_j)\otimes(ZM_j+M_jZ)_0,
 \qquad a,b\ne0.
\]
Here the subscript removes the trace. To check this take
$h=\operatorname{diag}(1,-1)$ on $W$. Write $U=V_+\oplus V_-$ in this basis. In the weight-two block
$\Lambda^3 V_+\otimes V_-\simeq\operatorname{End}(V)$ the action
on $N$ is $-ZN-NZ$. Its scalar input gives a nonzero map from
$A$ to $C$, necessarily proportional to $Qh\otimes Z$ by
Clebsch--Gordan. On traceless inputs the $T$-factor must be the
cross product, the unique map $T\otimes T\to T$ up to scale.
The same block therefore determines its matrix factor as stated.

Pair this variation with $(Y\otimes1)p$ and take $h=e_i$.
Write $N_i=\sum_j Q_{ij}M_j$. For cyclic $(i,j,k)$ the result,
after removing the trace pairing with $Y$, is
\[
 a[N_i,Z]+b\bigl([M_k,ZM_j+M_jZ]-[M_j,ZM_k+M_kZ]\bigr)=0.
\]
By commutativity this becomes
\[
 a[N_i,Z]+2b(M_kZM_j-M_jZM_k)=0.
\]
It holds also for scalar $Z$. Under the tensor identification above,
the first term belongs to $J\otimes\C I+\C I\otimes J$ and the
second to $J\otimes J$. Hence $N_i=0$ and $M_j\wedge M_k=0$.

Thus $QM=0$ and all two-by-two minors of the matrix of columns
vanish modulo $B$. These identities restrict to the Lagrangian
cone since the $K_1$-fixed linear forms restrict into $B$ and the
mixed matrices become symmetric traceless.

Now set $A=0$ as well. Viewing $M(s,t)$ as a matrix of binary
quadratics, we have $\Lambda^2M(s,t)=0$. In fact on the graph of
a matrix $X$ with Pl\"ucker scale $r$, the first three blocks
are $r,N=rX,L=r\Lambda^2 X$. Hence $\Lambda^2N=rL$ by density.
The scalar $r$ and $\tr N$ belong to $A$, and the trace-free
part of $N$ is an extreme coefficient of $M$. Translate by $K_1$.

The column minors allow the substitution $M=q\otimes Z$ with
$q\in T$, $Z\in J$. In degree $k$ the quotient by the minors is
$S^kT^*\otimes S^kJ^*$ since the minors interchange any two
column indices. The scalar products kill $(q,q)S^2J^*$, and
the coefficients of $\Lambda^2M$ kill $S^4W$ times all two-by-two
minors of $Z$. Together these give the degree-two equations of
the two factors in the diagonal subring and generate their ideal
there, by multiplication in equal degrees. The two-by-two minors
on traceless matrices define $\mathcal N$ by the Segre
ring of $v\phi$ modulo $\phi(v)$, or the even subring in $v$
modulo $(v,v)$ in the symmetric case. This proves equality
scheme-theoretically in the first two cases.

\smallskip\noindent\emph{The spinor cone.}
Write $V=\C^8$ with symplectic form $\omega$ and $U=W\otimes V$.
The half-spin square decomposes as
\[
 S^2\Delta_+=\Lambda^8_+U\oplus\Lambda^4U\oplus\C.
\]
The last two terms are the quadrics of the pure spinor cone
by the Clifford decomposition and Cartan multiplication
\cite[\S2]{Manivel}. Their $K_1$-invariants are
$S_{(2,2)}V\oplus\C$ by exterior Cauchy. Under $\Sp_8$ this is
\[
 V_{2\omega_2}\oplus V_{\omega_2}\oplus\C^{\,2}.
\]
For example, this follows by subtracting $\Lambda^4V$ from
$S^2(\Lambda^2V)$ and using $\Lambda^2 V=J\oplus\C$.
There is no $V_{\omega_4}$. But the scalar part of $S^2C$ is
$S^2J$, which contains $V_{\omega_4}$. Projection of the quadrics
to $S^2C$ cannot remove it. This copy therefore survives in $H_2$.

In the exterior model the graph is $r\exp(\alpha)$ for a bivector
$\alpha$. Denote the components by $p_j$.
The identity $p_2\wedge p_2=2p_0p_4$ gives on the joint quotient
\[
 M(s,t)\wedge M(s,t)=0,
\]
where $M=\sum_i e_i\otimes M_i\in T\otimes J$ is a binary quadratic
with primitive two-form coefficients. Indeed $p_0$ is in $A$ and
$p_2$ becomes the extreme coefficient of $M$. Translate by $\SL(W)$.

Set $A=B=0$ in the variation quadrics. On $C$ the pairing is
proportional to the product metric. The $M_i$ commute already
in $R$, since a generic graph is diagonal in four symplectic
planes, whose product of $\SL_2$'s fixes the graph vector.
Taking both variations in $\mathfrak{sp}(V)$ gives
$\sum_i[M_i,[Z,M_i]]=0$ for every symplectically skew-adjoint $Z$.
Put $S=\sum_iM_i^2$, $D=\sum_i M_i\otimes M_i$ as operators on
$V\otimes V$, and let $P$ interchange the factors. Since
$\mathfrak{sp}(V)=S^2V$, we obtain
\[
 D(1+P)=(S\otimes I+I\otimes S)(1+P)/2.
\]
Since $\tr M_i=0$ and $\tr_2((L\otimes N)P)=LN$, partial trace
gives $S=(10S+\tr(S)I)/2$. Taking the trace first gives
$\tr S=0$, hence $S=0$. Write $m^i_{ab}=\omega_{ae}(M_i)^e{}_b$
with summation over $e$. Then $m^i_{ab}=-m^i_{ba}$ and $D(1+P)=0$
reads
\[
 D_{abcd}:=\sum_i m^i_{ab}m^i_{cd}
          =-\sum_i m^i_{ad}m^i_{cb}=-D_{adcb}.
\]
Thus $(12),(34),(24)$ act by the sign on $D$. They generate
the symmetric group, so $D$ is a four-form. Primitivity follows from that of the $M_i$. Thus only
the primitive four-form part of the scalar products can survive.
Explicitly, the extra equations needed for the reduced cone are
\[
 \operatorname{pr}_{\Lambda^4_0 V}\sum_i M_i\wedge M_i=0,
\]
where in the wedge product we use the two-form model of $J$.

For the cross products take one variation in $\mathfrak{sp}(V)$,
the other in $T\otimes J\subset\mathfrak{so}(U)$. The projection of
the second action on $C$ is, up to a nonzero scalar,
\[
 (h\otimes Z)(e\otimes M)\longmapsto (h\times e)\otimes(ZM+MZ)_0.
\]
Indeed the two factors have multiplicity one, by Clebsch--Gordan
and the unique copy of $J$ in $J\otimes J$ (contract three primitive
two-forms in a triangle by the symplectic form). Nonvanishing follows
in the exterior model by wedging two primitive two-forms and projecting
onto $\omega\wedge J$ in degree four. For example, with $\eta_i$
the four symplectic pair forms, take both inputs $\eta_1-\eta_2$.
The contraction of their wedge has nonzero primitive part.
Pairing the two variations as in the ordinary case gives
\[
 M_i ZM_j-M_j ZM_i=0
\]
for all self-adjoint $Z$. Here the commutator terms vanish by
commutativity, which also allows scalar $Z$. This identity says that
$M_i\otimes M_j-M_j\otimes M_i$ kills $\Lambda^2V$. After lowering
indices the tensor $m^i_{ab}m^j_{cd}-m^j_{ab}m^i_{cd}$ is
fixed by $(24)$ and negated by $(12)$. The braid relation
$(12)(24)(12)=(24)(12)(24)$ forces it to vanish. This proves the Segre minors.

\medskip
\noindent\emph{The vertex.}
After the Segre substitution $M=q\otimes Z$, the ring in degree $n$
is a quotient of $S^nT^*\otimes S^nJ^*$. Write $L\subset S^2J^*$
for the primitive four-form quadrics. The equations just proved kill
\[
 S^4W\otimes I_2(\mathrm{IGr}(2,8)),\qquad
 \C(q\cdot q)\otimes L^\perp ,
\]
where $S^4W\subset S^2T^*$ is the traceless part.
Indeed $Z\wedge Z$ gives all Pl\"ucker quadrics on primitive
two-forms, by the hyperplane section of $\mathrm{Gr}(2,8)$
or the Cartan-square description. In particular $L$ is among them.
The missing equations $(q\cdot q)\otimes L$ are annihilated by
degree one. Indeed $S^4W$ times $T^*$ spans $S^3T^*$, since modulo
traceless quadrics all mixed monomials vanish and all squares agree.
Thus every cubic vanishes in that last quotient. The ideal of the
Segre product of the two closed orbits is generated by the indicated
quadrics together with the missing equations, by taking diagonal
subrings. The inclusion of the closed orbit and the degree-two
calculation now prove Proposition~\ref{section}.

\end{proof}

\section{Reverse freeness}\label{free}
The rank-three norm modules $J$ admit a second useful description.
Adjoining scalars gives the rank-four Jordan algebra $\mathcal L$
of symmetric, arbitrary or symplectically self-adjoint matrices,
respectively. Write $\det_r$ for the determinant in the first two
cases and the Pfaffian normalized at the identity in the last,
and $\tr_r$ for the corresponding trace (half the trace in the
last case). The compact pairing on $J$ is $\tr_r(XY)$.
With this convention the invariant cubic on $J$ is proportional
to $\tr_r(X^3)$, by restriction to the four eigenvalues of sum zero.

\begin{prop}\label{freeprop}
We have $R^{K_2}=S(A)$. For $d\ge0$ the multiplicity space
$\Hom_{K_2}(\sigma_d,R)$ is free over $S(A)$ with generators
$S^d T$ in degree $d$. In type $E_6$ only, add $S^{d-2}T$ in
degree $d+1$ if $d\ge2$.
\end{prop}
\begin{proof}
Form $\M=(R\otimes\C[\mathcal N])^{K_2}$, graded also by degree
in $Y\in\mathcal N$. Its $Y$-degree $d$ part is the required
multiplicity space. The open chart of the cone with first coordinate
$r\ne0$ consists of the graphs of $X\in\mathcal L$ with scale $r$.
The quartic and the column, with compatible choices of scale, are
\[
 F=\sum_{i=0}^4 a_i s^{4-i}t^i=r\det_r(sI+tX),\qquad
 c(Y)=\sum_{i=0}^2u_i s^{2-i}t^i
      =\frac Ft\,\tr_r((sI+tX)^{-1}Y).
\]
Indeed the determinant of $(v_+,v_-)\mapsto sv_++tv_-$ on a
four-plane gives $F$. Vary this map by $\epsilon Yv_+$ or
$\epsilon Yv_-$. The two derivatives are $tc(Y),-sc(Y)$ since
$\tr Y=0$. In the spin model the coefficients of the reduced
determinant are linear in the exterior powers of the bivector,
as are the coefficients obtained by differentiating the Pfaffian
in the direction $Y$. Division by $t$ is valid by primitivity.
These linear coordinates give the $A$ and $C$ summands by
Lefschetz decomposition, with $Y$ allowed to vary in $J$.

Put $P=\C[a_0,\ldots,a_4,u_0,u_1,u_2]$ and $e_i=a_i/r$,
$m_j=\tr_r(X^jY)$. We have $a_0=r$ and
\[
 (u_0,u_1,u_2)=r(-m_1,m_2-e_1m_1,-m_3+e_1m_2-e_2m_1).
\]
The reduced characteristic polynomial annihilates $X$ by generic
diagonalization. We compute on this chart using the first
fundamental theorems of classical invariant theory \cite{Weyl}.
One can pull back to $v,\phi$ or $v,w$ or $v$ in the descriptions
of $\mathcal N$, imposing the isotropy conditions by reductivity.

In the ordinary case scalar matrices act trivially on $(X,Y)$
so we may use $\mathrm{GL}(V)$. Contractions give traces of powers
and $\phi X^jv$. In the symplectic case they give traces and
$\omega(X^jv,w)$ since equal endpoints give zero. Thus the
localized algebra is $P[r^{-1}]$. Independence follows for
distinct eigenvalues $x_i$ by Vandermonde inversion since the four
local pairings can be prescribed arbitrarily with sum zero.
In the orthogonal case the same argument uses $v^t X^jv$ and
arbitrary squares $v_i^2$ of sum zero. For $\SO(V)$ one volume
tensor is also allowed. Joining two of its indices gives zero by
symmetry. Its four ends give a determinant of vectors $X^jv$,
hence a polynomial multiple of
\[
                   \delta=r^3\det[v,Xv,X^2v,X^3v].
\]
This is independent of the first generator over $P[r^{-1}]$
by reflection, and its square is a Gram determinant.

The Weyl element of $K_1$ exchanges $a_0,a_4$ and preserves $P$.
In the orthogonal case $\delta$ is $K_1$-invariant. In an eigenbasis
the determinant is a Vandermonde times $\prod v_i$, and under
$x_i\mapsto(c+dx_i)/(a+bx_i)$ the Vandermonde acquires the
factor $\prod(a+bx_i)^{-3}$, canceled by $r^3$. Thus $\delta$
is regular on both charts. The two loci $a_0=0$ and $a_4=0$
are distinct irreducible Schubert divisors on the normal Lagrangian
cone \cite{Std}. Their intersection still has codimension at least
two after taking the product with $\mathcal N$. This product is
normal since $\mathcal N$ is the spectrum of the even subring
of a normal quadric ring. Hence $\delta$ extends globally.
Intersecting $P[a_0^{-1}]$ and $P[a_4^{-1}]$ coefficientwise
now gives $P$ globally, with the additional free summand $P\delta$
in the orthogonal case. The bidegrees are $(1,0),(1,1),(3,2)$
for $a_i,u_i,\delta$, proving the assertion.
\end{proof}

\section{Triangular generation}\label{tri}
Let $E_k\subset R_k$ be the Cartan power of $C$, mapping onto
the ordinary summand of $H_k$. Put $E_0=\C1$, $E_1=C$ and
$T_{<d}=S(A\oplus B)\sum_{j<d}E_j$. This is a submodule for
$S(A\oplus B)$. It does not include the exceptional generator
$E_*$ in its defining list. Brackets denote isotypic components.

\begin{thm}\label{triang}
For $d\ge0$ in the first two cases and $d>0$ in type $E_8$,
\[
 R[\tau_d]\subseteq S(B)E_d+T_{<d},\qquad
 R[\sigma_d]\subseteq S(A)E_d+T_{<d}.
\]
In type $E_8$ one has $R^{K_2}=S(A)$ and
$R^{K_1}=S(B)(E_0+E_*)$.
\end{thm}

\subsection{Relations modulo \texorpdfstring{$B$}{B}}
In $R^\flat=R/(B)$ we claim
\begin{equation}\label{Q}
                 QM=0,\qquad \tr Q^2=\tr Q^3=0 .
\end{equation}
For the two Grassmannians only the cubic remains to be checked.
Pair two variations by $J_i\in\kk_1$ acting on $T$ by
$J_i x=e_i\times x$, contract against $Q_{ij}$ and sum.
The $C$ term vanishes by $QM=0$ and $\tr Q=0$.
The $A$ term is proportional to
$\sum Q_{ij}\tr([J_i,Q][J_j,Q])=-6\tr Q^3$, as is seen on
diagonal matrices and hence by density.

For $E_8$ denote the linear $B$-coordinate by $b$ and take as
$E_*$ the components of $b'=\pr_B\sum M_i\wedge M_i$.
On a diagonal graph of scale one use the four symplectic pair
forms $\eta_i$. By primitive projection of
$(\sum x_i\eta_i)^2/2$ the coefficients of $b$ on complementary
pairs agree and form, up to scale, the centered triple $y_0$ for
\[
 y=(x_1x_2+x_3x_4,\ x_1x_3+x_2x_4,\ x_1x_4+x_2x_3).
\]
By a fractional linear change we may take $x=(a,-a,d,-d)$.
Indeed, conjugate the involution exchanging the first two and the last
two points to $z\mapsto-z$. The common scale can be restored by
homogeneity. Set $D=a^2+d^2$, $P=ad$, $z=y_0=(-D,2P,-2P)_0$.
Use the three trace-orthonormal diagonal
directions with sign patterns $(++--),(+-+-),(+--+)$ divided by two
in the reduced four-coordinate space. The three binary quadratics
in these directions, divided by $r$, are
\[
 (a^2-d^2)st,\qquad -(a+d)(s^2-ad t^2),\qquad
 -(a-d)(s^2+ad t^2).
\]
They are pairwise orthogonal for the norm $pu-q^2/4$ on
$ps^2+qst+ut^2$. Their squared norms are
$-(a^2-d^2)^2/4,-ad(a+d)^2,ad(a-d)^2$.
The primitive projection of the wedge sum gives the centered
triple of these norms up to a common nonzero factor, by multiplying
the sign patterns entrywise on each pair.

Denote the triple of squared norms by $n$. For a triple $u$ let
$u_0$ denote subtraction of its mean and take powers entrywise.
Substituting $z=(-2D/3,D/3+2P,D/3-2P)$ gives
\begin{equation}\label{centered}
 n_0=-\tfrac34(z^2)_0,\qquad
 \sum_i z_i n_i=-\tfrac34\sum_i z_i^3 .
\end{equation}
Thus on this chart $b,b'$ are represented, up to fixed nonzero
factors, by $z,(z^2)_0$, respectively. The quartic is
$s^4-Ds^2t^2+P^2t^4$ and its second transvectant on quadratics,
\[
           h\mapsto F_{ss}h_{tt}-2F_{st}h_{st}+F_{tt}h_{ss},
\]
represents $Q$ up to scale. Its eigenvalues on the displayed
quadratics are $(8D,-4D-24P,-4D+24P)=-12z$. On the three sign
directions contraction by $b$ has eigenvalues proportional to
$z_i$. The matrix has zero diagonal and entries $z_i$ on
complementary pairs. Thus $QM$ is proportional to applying $b$
to the $J$ factor of $M$. Also $\tr Q^2$ is proportional to
$(b,b)$ and $\tr Q^3$ to $(b,b')$ by \eqref{centered}. These
identities hold on the cone by density, proving \eqref{Q}.

\begin{lemma}\label{two}
For $Y\in\mathcal N$ the coefficients in $Y$ of $(c(Y),c(Y))$
belong to the image of $S^2B$. In $E_8$ one also has $AE_*=0$
in $R^\flat$.
\end{lemma}
\begin{proof}
The squared length selects the $\one\boxtimes\sigma_2$ part
of $S^2C$, since quadratic functions on the cone form $\sigma_2$.
This type is absent from the joint section. Hence it comes from
$(A+B)R_1$. Among the products with an $A$ or $B$ factor only
$S^2B$ can supply it, by the $K_1$-types and the fact that
$\sigma_2$ is nontrivial.

In type $E_8$ put
\[
       L_{ij}=\pr_B(M_i\wedge M_j),\qquad b'=\sum_i L_{ii}.
\]
The components of $b'$ represent $E_*$. The traceless part of $L$
has type $\tau_2\boxtimes B$, also absent from the joint section.
Modulo $B$ it must therefore come from $S^2 A$ or $AC$, neither
of which contains that $K_2$-type. Thus $L_{ij}=\delta_{ij}b'/3$
in $R^\flat$. But \eqref{Q} gives $QL=0$, hence $Q_{ij}b'=0$ for all
$i,j$.
\end{proof}

\subsection{Two charts on the conic}
Set $E_*=0$ in the first two cases.
Lifting the joint section by induction on degree, and using the
lemma, gives
\[
 R^\flat=\overline E_*+\sum_{k\ge0}S(A)\overline E_k .
\]
Here and below bars denote images modulo $B$. We claim that
for $k\ge2$
\[
 (S^m A\,\overline E_k)[\tau_d]\ne0
             \quad\Longrightarrow\quad d\ge k+m.
\]
Fix a nonzero highest weight vector $Y$ in $J$. The powers of
the column $c(Y)$, with $K_2$-translates, contain $\overline E_k$ by construction.
Take the $k$th power of an extreme component and translate.
Since $K_2$ commutes with $K_1$, a bound for one column suffices.
In $R^\flat$ we have precisely the two relations needed for this bound,
\[
                 (c(Y),c(Y))=0,\qquad Qc(Y)=0.
\]
There is no need to impose a simultaneous Segre parametrization
on all the columns.

Identify the isotropic cone in $T$ with the image of $w\mapsto w^2$
for $w\in W$. Write $F$ for the binary quartic corresponding to
$Q$ and $g=Q_F(w^2)$. Thus the products of degree $m$ in $Q$
and degree $k$ in the column are a quotient of
\[
 U_{m,k}=
 \frac{\C[F,w]_{m,2k}}{\sum_{i=1}^3 g_i\C[F,w]_{m-1,2k-2}},
\]
where negative bidegrees give zero. For $w\ne0$, $g=0$ says
$F=w^3u$ with $u\in W$. For $w=s$ the equation is $F_{tt}=0$
in binary variables $s,t$, by the second transvectant.

We claim that substitution gives an injection
\[
 U_{m,k}\longrightarrow\C[w,u]_{2k+3m,m},\qquad
 f\longmapsto f(w^3u,w),\qquad k\ge2.
\]
Write $w=as+bt$. On $a\ne0$ complete $w$ by $t$ and on $b\ne0$
by $s$. The three $g_i$ are independent linear coordinates in
$F$ on either chart. If the substitution vanishes, write
$f=\sum_i g_i h_i$ locally with coefficients of degrees
$(m-1,2k-2)$. On the overlap the two triples differ by Koszul
relations $g_i e_j-g_j e_i$ since the $g_i$ form a regular
sequence there. The multipliers have $w$-degree $2k-4\ge0$. Each Laurent monomial of this degree in $a,b$
is regular on at least one chart. Split the multipliers accordingly
and correct the triples so they agree. Their entries then lie in
$\C[F,a,b]_a\cap\C[F,a,b]_b=\C[F,a,b]$. This proves injectivity, including
at the vertex. Clebsch--Gordan gives smallest highest weight
$2k+3m-m=2(k+m)$ in the target, as claimed.

For $k=1$ we need only exclude $\tau_1$ when $m>0$. A vector
covariant linear in a column $c$ has the form $P(Q)c$.
On a diagonal $Q$ with distinct eigenvalues the diagonal sign
group forces $P$ to be diagonal. The first entry is symmetric
in the other two eigenvalues, hence polynomial in the first and
$\tr Q^2$, since $Q$ is traceless. Permuting the axes and using
density gives a polynomial in $Q$ with coefficients in
$\C[\tr Q^2]$. By \eqref{Q} and $\tr Q^2=0$ only the constant term
survives. For $k=0$ every term already lies in $S(A)E_0$.

\begin{proof}[Proof of Theorem~\ref{triang}]
For $d>0$ the summand $\overline E_*$ has no $\tau_d$. The chart
bound and the single-column case leave only $k<d$ or $k=d,m=0$.
Thus in $R^\flat$ the $\tau_d$-component comes from
$T_{<d}+E_d$. Lifting homogeneous vectors introduces an error in
$B R_{n-1}[\tau_d]$ in degree $n$, since $B$ is $K_1$-trivial
and compact projection is exact. Inducting on $n$ proves the first
inclusion.

At $d=0$ the column case $k=1$ gives no invariants, since a
vector covariant of a diagonal $Q$ is fixed by its sign group
and hence zero. For $k=0$ all invariants are polynomials in
$\tr Q^2,\tr Q^3$ by restriction to diagonal matrices. By
\eqref{Q} only constants remain. Lifting as above gives the
stated generators of $R^{K_1}$.

For the reverse direction start with the degree-$d$ generators of
Proposition~\ref{freeprop}, which span $S^dT$ in the multiplicity
space.
Decompose its polynomials in $c=c(Y)$ as
\[
        \sum_{r=0}^{\lfloor d/2\rfloor}
             (c,c)^r\,\mathcal H_{d-2r}(c),
\]
where $\mathcal H_j$ denotes harmonic polynomials of degree $j$.
The coefficients of $\mathcal H_j(c(Y))$ span $E_j$ by Cartan
multiplication. Each squared length has coefficients in
$\operatorname{im} S^2B$ by Lemma~\ref{two}. Taking coefficients
on the cone of $Y$ therefore gives the stronger bound
\[
       R_d[\sigma_d]\subseteq
           \sum_{r=0}^{\lfloor d/2\rfloor} S^{2r}B\,E_{d-2r}.
\]

In type $E_6$ every additional generator has first index at most
$d-2$, hence belongs to $T_{<d}$ by the forward inclusion.
Multiplying by $S(A)$ completes the proof.
\end{proof}

\section{A ping-pong of compact types}\label{ping}
Take equivariant lifts $\widetilde E_j$ to $\Pi$, with
$\widetilde E_0=\C v$ and $v$ spherical. In type $E_8$ choose
$\widetilde E_*$ inside the ambient compact summand of degree
two, so that it has even parity. Otherwise set $\widetilde E_*=0$.
Set
$Y_{<d}=U_1U_2\sum_{j<d}\widetilde E_j$.
In the range of Theorem~\ref{triang} its inclusions give
\begin{equation}\label{filtered}
 \Pi[\tau_d]\subset U_2\widetilde E_d+Y_{<d},\qquad
 \Pi[\sigma_d]\subset U_1\widetilde E_d+Y_{<d}.
\end{equation}
Indeed the graded right sides contain the corresponding spaces
of symbols by PBW. Lift the leading term, project to the given
compact type and subtract to lower degree. The same proof gives
$\Pi^{K_2}=U_1v$ and $\Pi^{K_1}=U_2v+U_2\widetilde E_*$ in all
three cases. Together these copies generate by the joint section.

\subsection{Big lifts}
For $i\ne j$ and a $K_j$-type $\eta$, put
$\mathcal P_i(\eta)=\Hom_{K_j}(\eta,\Pi)$. Its associated graded is finite
over $R^{K_j}$ by finite generation of reductive covariants
(apply invariant theory to $R\otimes S(\eta^*)$ in auxiliary degree
one). By Theorem~\ref{triang}, $R^{K_j}$ is finite over $S(\p_i)$.
Thus $\mathcal P_i(\eta)$ is finitely generated over $U_i$.
Fix an irreducible $G_i$-module $\xi$. For every $\eta$ the space
$D_\eta=\Hom_{G_i}(\mathcal P_i(\eta),\xi)$ is finite dimensional, since
restriction to a finite-dimensional $K_i$-stable generating space
is injective and $\xi$ is admissible. Evaluation gives a surjection
\[
 \mathcal P_i(\eta)\longrightarrow \xi\otimes D_\eta^* .
\]
Indeed, in a basis of $D_\eta$ the component maps are independent.
A proper image in this finite direct sum of copies of $\xi$ would
be killed by a nonzero map to $\xi$, contradicting independence
by Schur's lemma. Taking the sum over $\eta$ after tensoring with
$\eta$ gives a quotient of $\Pi$ with multiplicity space
\[
 \Theta_j(\xi)=\bigoplus_\eta \eta\otimes D_\eta^* .
\]
Its kernel is the intersection of the kernels of all $G_i$-maps
$\Pi\to\xi$, as is seen by restricting to each $K_j$-isotypic
component. Hence it is stable under both groups. The commuting
action on the quotient acts on the multiplicity space by Schur's
lemma, since $\xi$ is finitely generated. This constructs the
maximal isotypic quotient and proves admissibility. In particular
we have
\begin{equation}\label{adjunction}
 \Hom_{G_1\times G_2}(\Pi,\pi\boxtimes\rho)
 \simeq\Hom_{G_2}(\Theta_2(\pi),\rho)
 \simeq\Hom_{G_1}(\Theta_1(\rho),\pi)
\end{equation}
for irreducible $\pi,\rho$, by factoring through the two quotients.

Write $[X:\eta]=\dim\Hom_K(\eta,X)$ for compact multiplicity.

Whenever $\Hom_{K_2}(\eta,R)$ is free over $S(A)$ on homogeneous
compact generators $F$, equivariant lifts induce
\[
             U_1\otimes_{U(\kk_1)}F\simeq \mathcal P_1(\eta).
\]
The associated graded map for the shifted PBW filtration is the
given free presentation. By Proposition~\ref{freeprop} and
reciprocity, writing $m_j=[\pi:\tau_j]$ with $m_j=0$ for $j<0$,
\begin{equation}\label{multiplicity}
 [\Theta_2(\pi):\sigma_d]=
 \sum_{r\ge0}m_{d-2r}+
 \begin{cases}\sum_{r\ge0}m_{d-2-2r}&E_6,\\0&E_7,E_8.\end{cases}
\end{equation}
Here $S^d T=\bigoplus_{0\le r\le d/2}\tau_{d-2r}$. This gives
nonvanishing for every $\pi$.

\subsection{The first surviving copy}
Let $Q=X_1\boxtimes X_2$ be a nonzero product quotient with
admissible factors. Suppose $d$ is the first index for which
$\widetilde E_d$ has nonzero image $e_d$, and $d>0$ if the
ambient group is $E_8$. Then \eqref{filtered} gives
\begin{equation}\label{twoways}
 Q[\tau_d]=U_2e_d,\qquad Q[\sigma_d]=U_1e_d .
\end{equation}
Indeed the lower terms die and the reverse inclusions follow by
commutation. Hence
\[
 X_1=U_1 X_1[\tau_d],\qquad X_2=U_2 X_2[\sigma_d],
 \qquad [X_1:\tau_d]=[X_2:\sigma_d].
\]
The first equality of \eqref{twoways} gives
$X_1[\tau_d]\otimes X_2=U_2 e_d$, contained in
$X_1[\tau_d]\otimes U_2 X_2[\sigma_d]$. This proves generation
of $X_2$, and the second equality proves generation of $X_1$.

Put $P=\Hom_{K_1}(\tau_d,X_1)$ and
$S=\Hom_{K_2}(\sigma_d,X_2)$. The inclusion of the matching copy
is represented by a tensor $h\in P\otimes S$. Let $P_0$ be the
image of contraction $S^*\to P$ with $h$. The space $U_2 e_d$
lies in $(\tau_d\otimes P_0)\otimes X_2$, since $U_2$ leaves the
first factor alone. By \eqref{twoways}, $P_0=P$. Hence
$\dim P\leq\dim S$. Reversing the roles gives a surjection
$P^*\to S$ and $\dim S\leq\dim P$. This proves equality without
any multiplicity-one assumption on the compact types.

Fix an irreducible on either side and take its maximal isotypic
quotient, assumed nonzero. On the first side let $d$ be the
least index of a $\tau_d$ in the fixed representation, on the
second the least index of a $\sigma_d$. For $E_6,E_7$ the index
exists by joint generation. For $E_8$ assume for now that it
exists and is positive. In each case the fixed factor forces the
earlier ordinary copies to die and \eqref{filtered} forces the
copy at $d$ to survive. The same holds after replacing the big
lift by any nonzero quotient.

Consequently the big lift is generated by its matching isotypic
component. It has finite length by admissibility and finite
generation \cite{Wallach}. In each nonzero quotient the matching
multiplicity is unchanged, since it equals the fixed multiplicity.
Every proper submodule therefore has zero projection onto the
generating isotypic component. Since compact projection commutes
with arbitrary sums of submodules, their sum also has zero
projection onto this component and is therefore proper. This proves uniqueness of the simple
quotient and multiplicity one by Schur's lemma. Together with
\eqref{adjunction} it proves Theorem~\ref{howe} for $E_6,E_7$.

In $E_8$ a nonspherical $\pi$ has a partner of finite positive
least distinguished index by \eqref{multiplicity} and
\eqref{twoways}. If $\rho$ has no distinguished type at all,
every ordinary copy dies in $\Theta_1(\rho)\boxtimes\rho$.
Equation \eqref{filtered} kills all positive $\tau_d$, so the
first group acts trivially since $[\kk_1,\p_1]=\p_1$.
This lift is a finite sum of copies of $\one$ by admissibility.

\section{The two quotients of the trivial lift}\label{trivial}
For the rest of the paper the ambient group is $E_8$. Abbreviate
$(\g_2,K_2,U_2)$ to $(\g,K,U)$, $\kk=\kk_2$, $\p=B$ and put
$M=\Theta_2(\one)=\Pi_{\g_1}$. The images of $v$ and
$\widetilde E_*$ generate it, so it has finite length.
We use the same letters for their images.
The central element $-1$ of $\mathrm{Spin}(16)$ acts on ambient
degree $n$ by $(-1)^n$. It commutes with the compact groups and
anticommutes with the noncompact spaces, so it descends to $M$.
Use its signs as superscripts. We use dimensions to denote
several irreducible $K$-types.

\subsection{Six compact types}
For an irreducible $K$-module $D$ put $\M_D=\Hom_K(D,R)$.
For any $D$ with free homogeneous generators $F_i$ over $S(A)$
the PBW argument in Section~\ref{ping} gives $[M:D]=\sum_i\dim F_i^{K_1}$.
Here are the only multiplicity spaces we need. The number in parentheses
after a generator is its cone degree.
\[
\begin{array}{c|c|c|cc}
D &\text{highest weight}& S(A)\text{-free generators of }\M_D
 &[M^+:D]&[M^-:D]\\ \hline
1&0&\one(0)&1&0\\
27&\omega_2&T(1)&0&0\\
36&2\omega_1&0&0&0\\
42&\omega_4&\one(1),\ \one(2)&1&1\\
308&2\omega_2&S^2T(2)&1&0\\
315&\omega_1+\omega_3&\Lambda^2 T(2)&0&0
\end{array}
\]
Indeed
$S^2J=\one\oplus J\oplus B\oplus308$ and
$\Lambda^2J=\kk\oplus315$ by the symplectic tensor rule.
For the passage to the last two columns lift each homogeneous
generator space $F$ compact-equivariantly in the same parity.
The induced map from the sum of
$U(\mathfrak{sl}_3)\otimes_{U(\mathfrak{so}_3)} F$
to $\Hom_K(D,\Pi)$ is an isomorphism by the shifted PBW filtrations.
Taking coinvariants retains exactly $F^{K_1}$ with its original sign.

The rows for $1,27,308$ are Proposition~\ref{freeprop}. On the
spinor graph the stabilizer $\Sp_2^4$ of a generic diagonal $X$
fixes no vector in $\kk$, proving the row for $36$. The columns
of the mixed coordinate replace $(X^j)_0$ for $1\le j\le3$
by the triangular moment formulas. For any global $K_1$-stable
basis on the chart $a_0\ne0$ the coefficientwise intersection
of the two charts in Section~\ref{free} proves global freeness.

For $\Lambda^2J$ symplectic invariant theory gives just the exterior
products of two of the three coordinates. Indeed with four free
indices there are two chains. A pairing crossing between the two
output pairs is unchanged on interchanging those pairs, since both
chains are skew forms. It is killed by antisymmetrization. The
remaining products are independent on the diagonal and have zero
$\kk$ component. This proves the row for $315$.

For $B$ use the diagonal notation of Section~\ref{tri}.
The $\Sp_2^4$-fixed vectors are linear combinations of
$\eta_i\wedge\eta_j$ whose coefficients have zero row sums,
or equivalently centered triples on complementary pairs.
Every polynomial equivariant triple on this diagonal is a combination
of $y_0$ and $(y^2)_0$ over the symmetric polynomials in the $x_i$,
with squares taken entrywise. Indeed the determinant of these two
columns in the sum-zero plane is proportional to
$\prod_{i<j}(y_i-y_j)=\pm\prod_{i<j}(x_i-x_j)$.
Both Cramer numerators are alternating in the $x_i$, hence divisible
by this Vandermonde. This also gives independence.

On dividing by $r$, the linear $b$ restricts to a multiple
of $y_0$. The restriction of $b'/r^2$ has degree four in the
$x_i$ since the mixed coordinates have degrees $1,2,3$ and
opposite weights pair. Thus its coefficient of $(y^2)_0$ is
constant. It is nonzero by \eqref{centered}, since on the
specialized diagonal $z=y_0$ and
$(z^2)_0=(y^2)_0-\frac23(\sum y_i)y_0$, with $y_0,(y^2)_0$
generically independent there. Thus $b,b'$ form a basis on the chart
and hence globally. In particular the two copies $B^-,B^+$
in $M$ are the images of $Bv$ and $\widetilde E_*$.

\subsection{A test using the minuscule representation}
Let $\rho:\g\to\End(J)$ be the minuscule representation of dimension $27$ and let $(X_a)$ be a basis
of $\p$ orthonormal for a fixed invariant form. Consider
\[
 \mathcal D=\sum_a X_a\otimes\rho(X_a)\ \in
 (U\otimes\End(J))^K .
\]
For $y\in\p$ write $D_j(y)$ for the coefficient of $\mathcal D^j$
obtained by applying $L\mapsto\tr(\rho(y)L)$ to its second factor.
Thus $D_j$ is a $K$-map from $\p$ to $U$.
The trace pairing is nondegenerate on $\rho(\p)$.

\begin{lemma}\label{operators}
In any $(\g,K)$-module generated by a fixed vector $v$ spanning
the entire $K$-fixed space, its $B$-isotypic component is spanned
by $D_j(y)v$ for
\[
 j=1,4,5,7,8,11,\qquad y\in\p.
\]
\end{lemma}
\begin{proof}
We justify the assertion at the level of symbols first. On $\p$
the symbols of $D_{d-1}$ are the gradients of
$f_d(x)=\tr(\rho(x)^d)/d$ for $d=2,5,6,8,9,12$.
On a split Cartan $\h\subset\p$ these are basic Weyl invariants.
For completeness here is a check. The degrees are the fundamental
degrees of $W(E_6)$. Under the
maximal rank $A_5+A_1$ the $27$ is $\Lambda^2\C^6\oplus
((\C^6)^*\otimes\C^2)$ up to duality. Its weights on the Cartan
are $a_i+a_j$ for $i<j$ and $-a_i\pm x$, with $\sum a_i=0$.
Use the independent symmetric coordinates $z=x^2$ and
$p_j=\sum_i a_i^j$ for $2\leq j\leq6$. At $z=1$, $p_j=0$ the
Jacobian of the $f_d$ in the order $(z,p_2,p_3,p_4,p_5,p_6)$ is
\[
 \begin{pmatrix}
 6&3&0&0&0&0\\
 0&0&-4&0&-12/5&0\\
 6&5&0&5&0&-4\\
 6&7&0&35/2&0&7\\
 0&0&-56/3&0&-28&0\\
 6&11&0&165/2&0&154
 \end{pmatrix},
 \qquad \det=-272160.
\]
Indeed modulo products of positive-degree $p_j$ the pair sums
contribute $(6-2^{d-1})p_d/d$, and the other weights give the
binomial expansion. Here $p_d$ has zero linear part for $d>6$.
Thus the polynomials are independent and the degrees give the
full invariant ring by its Hilbert series.

A $K$-equivariant polynomial map $\p\to\p$ takes $\h$ into $\h$.
Indeed on the root-space complement the sign group generated by
$\alpha^\vee(-1)$ has no fixed vectors there. Each root has an odd pairing
with some coroot. Here we use the split group and the simply laced
root system of rank greater than one. Restriction is injective by
density of the $K$-saturation of $\h$. On $\h$ expand the map in
the gradients above. Their determinant is alternating of degree
$1+4+5+7+8+11=36$, so it is a nonzero multiple of the product of
the positive roots. Each Cramer numerator is alternating as well.
Thus all coefficients are invariant polynomials. Express them in
the $f_d$ and extend to $\p$. This proves generation of all symbols.

Now use the PBW filtration on $U/U\kk$, with associated graded
$S(\p)$. Each invariant polynomial coefficient has a $K$-invariant
symmetrization in $U$. Multiply $D_j$ by these lifts on the right
and subtract to lower the filtration degree. This works in $U/U\kk$
because right multiplication by an invariant preserves $U\kk$.
Induction expresses every covariant in this way. When applied to
$v$ the right factors act by scalars. Finally compact complete
reducibility lifts all $B$-maps into the cyclic module to such
covariants.
\end{proof}

\begin{lemma}\label{parity}
Suppose a module $N$ has an involution commuting with $K$ and
anticommuting with $\p$, and the multiplicities in the last two
columns of the table. If $v_N$ is its fixed spherical vector, then
$(Uv_N)[B]\subseteq N^-[B]$.
\end{lemma}
\begin{proof}
Apply $\mathcal D$ successively to $v_N\otimes I$ in
$(N\otimes\End(J))^K$, by left matrix multiplication in the
second factor. Each step reverses the sign on $N$. Since
\[
 \End(J)=\one\oplus27\oplus36\oplus42\oplus308\oplus315,
\]
the odd part of this invariant space uses only $N^-[B]$.
But $B\otimes B$ contains no $B$. Indeed an invariant trilinear
form on $B$ vanishes on triples of decomposable Lagrangian
four-vectors. For three pairwise transverse Lagrangians, the
third is the graph of a nondegenerate symmetric form relative to
the first two. A reflection for this form acts by determinant
$-1$ on all three Lagrangians. It therefore negates the value
of the trilinear form. Such triples are dense, and the vectors
on the Lagrangian cone span $B$.

Consequently every step from odd to even has zero projection
onto $N^+[B]$. In particular $D_j(y)v_N$ has zero even $B$
component for every $j$. Apply Lemma~\ref{operators} to $Uv_N$.
\end{proof}

\begin{prop}\label{twoheads}
$M$ has precisely two simple quotients $L_0,L_1$, each once.
They are generated respectively by the spherical line and by
the even $42$. Only $L_0$ is spherical.
\end{prop}
\begin{proof}
Write $M[B]=B^-\oplus B^+$ as above.
Lemma~\ref{parity} gives $(Uv)[B]\subseteq B^-$. Equality holds
because the map $\p\to M$, $X\mapsto Xv$, is the surviving
degree-one generator in the PBW calculation above. In particular
the image of $B^+$ in $M/Uv$ is nonzero. This quotient is generated
by that one copy of $B$, so every proper submodule misses it.
The sum of all proper submodules is therefore proper, giving a
unique simple quotient.

For the other direction use the $K$-finite contragredient $M^\vee$,
with the transposed involution. It has the same table, as the types
are self-dual. If $v^*$ is its spherical functional with $v^*(v)=1$,
Lemma~\ref{parity} shows that $Uv^*$ annihilates $B^+$.
Consequently $v^*$ annihilates $UB^+$, and $M/UB^+$ is nonzero.
It is generated by its spherical line and has a unique simple
quotient by the same argument.

Finally any simple quotient either kills $v$ or is spherical.
In the latter case the image of $UB^+$ cannot be the whole quotient,
since $UB^+$ has no fixed vectors by exactness of compact projection
and the calculation with $v^*$. Thus it kills $B^+$. The two simple
quotients exhaust the possibilities. Each occurs once, since the
respective cyclic generating type occurs once in its source quotient.
\end{proof}

In $\one\boxtimes L_1$ every ordinary copy dies, including
$\C v$. By \eqref{filtered} no positive $\sigma_d$ occurs in
$L_1$. Section~\ref{ping} and \eqref{adjunction} now give
$\Theta_1(L_1)=\one$ and exclude any other occurring representation
without distinguished types.

\section{Localization and the last fiber}\label{local}
Let $\s=\g_1$, $Z=Z(U_1)=\C[c,t]$ with Harish--Chandra
coordinates $c=\sum\lambda_i^2-2$, $t=\sum\lambda_i^3$,
$\sum\lambda_i=0$. The origin is the character of $\one$.
Put
\[
       \B=Uv\ \subseteq\ \mathcal E=ZUv\ \subseteq\
       \A=\Pi^{K_1}.
\]
We first remove the extra generator when the first character
is fixed, and then compare distinct characters.
Recall that for a split group spherical irreducibles are determined
by their infinitesimal characters, with one-dimensional fixed
spaces \cite{Knapp,Wallach}.

\begin{prop}\label{firstlocal}
$(c,t)(\A/\mathcal E)=0$. Every nontrivial spherical $\pi$
has a unique irreducible quotient of its big lift. This quotient
is spherical and occurs once.
\end{prop}
\begin{proof}
Use the same letters $b,b'$ for the maps from $B$ to $\A$
given by $y\mapsto yv$ and the even lift of the quadratic generator.
The free bases of Section~\ref{trivial} give
\[
          \A^K=Zv\simeq Z,\qquad \Hom_K(B,\A)=Zb\oplus Zb'.
\]
Indeed take $K_1$-invariants on symbols, where $S(A)^{K_1}$
is freely generated by the leading terms of $c,t$, then lift
by degree. The involution of Section~\ref{trivial} fixes $c$
and negates $t$. Thus the operators of Lemma~\ref{operators}
satisfy, by degree and parity,
\[
 D_4v=\alpha t b+(\beta c+\gamma)b',\qquad
 D_5v=P_2(c)b+\delta t b',\qquad \deg P_2\le2 .
\]
Passing to $M$ gives $\gamma=0$ since both central coordinates
vanish and $b'$ survives outside the spherical submodule.

We check $\beta\delta\ne0$ on symbols. The two-plane of
$\Sp_2^4$-fixed vectors in $B$ has the centered coordinates $z_i$
above. The action of $B$ in the $27$ is proportional to four-form
contraction since $B$ occurs once in $\End(J)$ and contraction
is a nonzero equivariant map. Up to common scale its eigenvalues
are $2z_i$ once and $-z_i$ eight times for each $i$. Indeed the
first three are the sign directions of Section~\ref{tri}, and contraction on a mixed
pair of planes acts by minus its pair coefficient, with two
complementary pairs of dimension four. Thus on this plane $f_j$
is a nonzero multiple of $p_j=\sum z_i^j$ for $j=5,6$. With
$p_1=0$,
\[
 p_5=\tfrac56p_2p_3,\qquad
 p_6=\tfrac14p_2^3+\tfrac13p_3^2 .
\]
The gradients at a fixed point of $\Sp_2^4$ lie in the fixed
plane by equivariance. Its metric is proportional to the ordinary
one by permutation symmetry. For the latter metric we obtain
\[
 \nabla p_5=\tfrac53p_3z+\tfrac52p_2(z^2)_0,\qquad
 \nabla p_6=\tfrac32p_2^2z+2p_3(z^2)_0 .
\]
Here $\nabla p_3=3(z^2)_0$ since we differentiate on the
trace-zero plane. The chart fills a dense subset of this plane,
and $z,(z^2)_0$ are generically independent. By \eqref{centered}
these are the symbols of $b,b'$ up to scale. The eigenvalues
of $Q$ show that the symbols of $c,t$ are nonzero multiples
of $p_2,p_3$. Comparing the second components in the two
gradients proves $\beta\delta\ne0$.

Thus $cb',tb'$ take values in $\mathcal E$. Since $\A$ is
generated over $U$ by $v,b'(B)$, this proves the annihilation.

For nontrivial spherical $\pi$ some element of $(c,t)$ acts
by a nonzero scalar. In $\pi\boxtimes\Theta_2(\pi)$ the image
of $\mathcal E$ therefore exhausts the $K_1$-fixed space.
As $Z$ acts by scalars, the lift is generated by the spherical
line coming from $v$, its only such line by \eqref{multiplicity}.
This proves the assertion by the argument of Section~\ref{ping}.
\end{proof}

\subsection{Matching the centers in the quaternionic real form}
For $z\in Z(U)$ write $zv=\Phi(z)v$ with $\Phi(z)\in Z$.
Freeness of $Zv$ and commutation give an algebra homomorphism.
We compute it on the whole minimal representation. Write
$a=x_1-x_2$, $b=x_2-x_3$ for the Dynkin labels of an $A_2$
parameter $x$, where $\sum x_i=0$. Use Bourbaki numbering for $E_6$.

\begin{prop}\label{match}
Up to interchanging $a,b$, the homomorphism $\Phi$ in
Harish--Chandra coordinates is pullback by
\begin{equation}\label{affine}
 (a,b)\longmapsto (a-3,1,1,1,1,b-3)
 =\rho_{D_4}+a\omega_1+b\omega_6 ,
\end{equation}
where $D_4$ consists of nodes $2,3,4,5$. For every $z\in Z(U)$,
$z$ and $\Phi(z)$ act identically on $\Pi$.
\end{prop}

\begin{proof}
Following the method of \cite{HPS}, use the pair
$\mathrm{SU}(2,1)\times E_{6,\mathrm{cpt}}$ in $E_{8(-24)}$.
Its complexification is the same regular pair. The quaternionic
minimal representation has compact types \cite[Theorem 4.1]{GW}
\[
 \Pi_q=\bigoplus_{r\ge0} S^{r+8}\C^2\boxtimes V_{r\omega_7}
 \qquad\text{for }\mathrm{SU}(2)\times E_7.
\]
The first factor and the circle centralizing $E_6$ in $E_7$ give
the maximal compact of $\mathrm{SU}(2,1)$ up to isogeny. Take the
compact root to be $e_1-e_3$ and the circle generator to be
$\operatorname{diag}(1,-2,1)$ in the complexified Cartan.
Write $F_{m,n}$ for the $E_6$-module of highest weight
$m\omega_1+n\omega_6$. Choosing the orientation of the circle, we have
\[
 56=\one_3\oplus (F_{1,0})_1\oplus(F_{0,1})_{-1}\oplus\one_{-3}.
\]
The subscripts are circle weights. Denote the two invariant
generators by $u_+,u_-$ and the middle summands by $X,Y$.

\smallskip\noindent\emph{Branching.}
In the Cartan algebra $R_q=\bigoplus_{r\ge0} V_{r\omega_7}$ we claim
\[
 R_q/(u_+,u_-)=\bigoplus_{m,n\ge0}(F_{m,n})_{m-n}
 \quad\text{with }F_{m,n}\text{ in degree }m+n.
\]
Indeed the quadrics of the highest weight cone in the $56$ form
the adjoint $133$, since $S^2(56)=V_{2\omega_7}\oplus133$.
Modulo the two lines they kill the complements of the Cartan products
in $S^2X,X\otimes Y,S^2Y$, respectively $Y,\one+78,X$ as $E_6$-modules.
To see that none of these equations disappears, use the invariant
alternating form on the $56$. The quadrics are
$w\mapsto\langle Tw,w\rangle$ for $T\in\e_7$.
The circle and $\e_6$ act faithfully on $X$, giving the scalar
and adjoint equations. The degree $-2$ part of $\e_7$ acts
nontrivially from $X$ to $Y$ since it generates the $56$ from
the top line by successive applications (PBW for the maximal
parabolic at node $7$). The opposite action gives the other equation.

These pairwise relations leave at most the Cartan product in each
bidegree. Indeed in the dual tensor power each pair must lie in its
Cartan component, so the total Casimir, the sum of the individual
Casimirs and twice the pairwise tensor Casimirs, has its maximal
eigenvalue. Only the Cartan component attains it.
Products of highest weight vectors in $X,Y$ are nonzero in the
domain $R_q$. They survive the quotient since the bound just proved,
by induction on degree, excludes $F_{m,n}$ below degree $m+n$.
This proves the claim.

Multiplication by $u_+^i u_-^j$ now gives all copies of $F_{m,n}$.
They are independent since multiplication is injective and degree
and circle weight determine $i,j$. Thus for $d=m+n+8$ the
multiplicity space $M_{m,n}=\Hom_{E_6}(F_{m,n},\Pi_q)$ has types
\begin{equation}\label{compactlift}
 \bigoplus_{i,j\ge0} S^{d+i+j}\C^2\boxtimes\chi^{m-n+3i-3j},
\end{equation}
where $\chi$ is the circle character of weight one.
The raising action of $\C^2\otimes56$ from degree $r$ to $r+1$
is Cartan multiplication up to a nonzero scalar. It has multiplicity
one and cannot vanish since otherwise degrees through $r$ would
form a submodule. The two invariant lines give the two raising
maps for $\mathrm{SU}(2,1)$, increasing $i$ or $j$ by one.
Both are nonzero, and so are their adjoints by unitarity.
Thus \eqref{compactlift} is multiplicity free and connected by
the action, proving irreducibility.

\smallskip\noindent\emph{Infinitesimal character.}
These are the compact types of the nonholomorphic discrete series
with parameter $(m+4,n+4)$: for the indicated positive roots
$\rho_c=\rho_n=(e_1-e_3)/2$, and the two noncompact positive
roots increase the compact highest weight by one and change
the circle weight by $\pm3$ in the Blattner formula \cite{Knapp}.
We verify the character directly to avoid any uniqueness assumption
about compact types.

Write $\eta=(\eta_1,\eta_2,\eta_3)$ for the trace-zero highest
weight of the bottom type. Thus
$\eta_1-\eta_3=d$ and $\eta_1-2\eta_2+\eta_3=m-n$.
On $\C^3\otimes M_{m,n}$ take the tensor Casimir
$L=\sum e_{ij}\otimes E_{ji}$, with $e_{ij}$ matrix units and
$E_{ji}$ their transposes projected to $\mathfrak{sl}_3$.
If $x$ is the infinitesimal character, then
\[
 \prod_{k=1}^3(L+1-x_k)=0 .
\]
Indeed the coefficients are central via Harish--Chandra.
On a finite-dimensional module of highest weight $\nu$ the
summands of the tensor product have highest weights
$\nu+e_k-\frac13(1,1,1)$ when dominant. Taking half the difference
of the total and the two individual Casimirs gives
$(\nu+\rho)_k-1$. This proves the universal identity since
finite-dimensional modules separate the enveloping algebra
(by matrix coefficients on $\SL_3$).

The smallest $\mathrm{SU}(2)$-type $S^{d-1}$ occurs once, from
the doublet on coordinates $1,3$ tensored with the bottom type.
Only the $1,3$ block contributes to its projection. Its tensor
Casimir acts by $(\eta_1+\eta_3)/2-(d+2)/2=\eta_3-1$,
using the scalar and $\mathfrak{sl}_2$ parts of the block.
Hence $\eta_3$ is one of the $x_k$. Applying the same argument
to the contragredient, with parameter $-x$ and bottom weight
$(-\eta_3,-\eta_2,-\eta_1)$, gives $\eta_1$ as well.
They are distinct, so the trace condition gives $x=\eta$ up to
permutation. Its labels are $(m+4,n+4)$.

The $E_6$ character is $\rho_{E_6}+m\omega_1+n\omega_6$,
as in \eqref{affine}. Pullback takes Weyl invariants to Weyl
invariants: the restricted Weyl group of $E_{6(-26)}/F_4$ is
$S_3$, and its representatives in the full Weyl group can be
adjusted by $W(D_4)$ to preserve the positive $D_4$ roots.
In the coordinates $a,b$ the two simple restricted reflections act by
\[
 (a,b)\longmapsto(-a,a+b),\qquad
 (a,b)\longmapsto(a+b,-b),
\]
corresponding to the transpositions of $x_1,x_2$ and $x_2,x_3$,
respectively.
Thus $z$ and its pullback agree on every compact $E_6$-isotypic
space of $\Pi_q$. Their difference belongs to the Joseph ideal,
so the identity transfers to $\Pi$ by \cite[Lemma 2.1]{Li}.
Evaluation on $v$ identifies the pullback with $\Phi$.
\end{proof}

\subsection{Helgason's example and the image of the center}
Let $X_0=E_{6(-26)}/F_4$. Its restricted roots have type $A_2$
and multiplicity eight. The centralizer of the split Cartan
in the compact Lie algebra has type $D_4$ as in \eqref{affine}.
Identify the dual split Cartan with $a\omega_1+b\omega_6$.
The half sum of the compact centralizer's positive roots is
$\rho_{D_4}=\rho_{E_6}-4(\omega_1+\omega_6)$.
Under Harish--Chandra's isomorphism
$\mathbb D(X_0)\simeq\C[c,t]$, the action of the center is
restriction with precisely this shift: the spherical principal
series is induced from the trivial representation of the compact
centralizer. Thus Proposition~\ref{match} identifies the two
homomorphisms. We compute the failure of surjectivity in this
exceptional case of Helgason \cite{Hel}.

\begin{prop}\label{central}
Put $p_\pm=(12,\pm18)$. Then
\[
 \Phi(Z(U))=\{f\in Z:f(p_+)=f(p_-)\}
 =\C[c,t^2,(c-12)t,(t^2-324)t].
\]
\end{prop}
\begin{proof}
The triples $(2,1,-3)$ and $(3,-1,-2)$ give $p_-$ and $p_+$.
Their images under \eqref{affine} are $(-2,1,1,1,1,1)$ and
$(1,1,1,1,1,-2)$. Applying $s_1$ then $s_3$ to the first and
$s_6$ then $s_5$ to the second gives in both cases
$\rho_{E_6}-\omega_4$. This proves the equal-value condition.

Normalize roots to have squared length two. Let $P_j$ be the
pullback of the invariant $\tr_{27}(H^j)$ for the $27$ of highest
weight $\omega_1$. Under $D_4$ the $27$ consists of three lines
and the three triality modules. On the split plane the lines have
weights $2x_i$ and the eight-dimensional summands have weights
$-x_i$. Indeed the highest line has value
$(4a+2b)/3=2x_1$, and lowering by $\alpha_1$ gives
$2x_1-a=-x_3$. Restricted Weyl symmetry gives the other summands.
On each triality module $\rho_{D_4}$ has eigenvalue multiset
$S=\{-3,-2,-1,0,0,1,2,3\}$, by triality and the vector
representation. Hence
\[
 P_j=\sum_{i=1}^3\left((2x_i)^j+\sum_{r\in S}(r-x_i)^j\right).
\]
Using $x_i^3=(c+2)x_i/2+t/3$ gives
\begin{align*}
 P_2&=12(c+9),\qquad P_5=20(c-12)t,\\
 P_6&=18c^3+318c^2+3996c+11628+24t^2,\\
 P_9&=56t(t^2-324)+21(9c^2+134c+624)(c-12)t.
\end{align*}
Thus all four displayed generators belong to the image.
Writing $f=g(c,t^2)+t h(c,t^2)$, the condition is exactly
$h(12,324)=0$, which proves the reverse inclusion.
\end{proof}

The conductor of $\Phi(Z(U))$ in $Z$ is
\[
 \mathfrak f=\{f\in Z:fZ\subseteq\Phi(Z(U))\}
 =\mathfrak m_{p_+}\cap\mathfrak m_{p_-}
 =(c-12,t^2-324).
\]
Indeed, if $f$ belongs to the conductor, then both $f$ and $tf$
take equal values at $p_+$ and $p_-$. Since $t$ separates the two
points, $f$ vanishes at both. Conversely, every multiple of such
an $f$ vanishes at both points.

\subsection{The two exceptional fibers}
\begin{lemma}\label{deg}
The representations $\pi_\pm$ of Theorem~\ref{howe} are irreducible
and their common spherical partner is $\mu$.
\end{lemma}
\begin{proof}
The two normalized inductions have parameters
$\pm(2,1,-3)$, by adding the $\SL_2$ half sum to the inducing
parameter. To check irreducibility, use their even homogeneous function
models on three-space or its dual of degrees $l=3,-6$.
Each even spherical harmonic degree $j$ occurs once. On
$|x|^{l-j}H_j(x)$ the raising component of a symmetric traceless
matrix is proportional to $l-j$ by differentiation, with
nonzero Cartan multiplication by harmonic quadratics. Duality
with degree $-3-l$ by integration on the sphere gives a nonzero
lowering component for $j\ge2$ when $l+j+1\ne0$. Neither arrow
vanishes in the indicated parity.

The two characters are $p_\pm$ in some order. By
Proposition~\ref{firstlocal} both lifts have a spherical quotient.
By Proposition~\ref{match} and the first calculation in the proof
of Proposition~\ref{central}, its infinitesimal character in either
case is $\rho_{E_6}-\omega_4$. This is the infinitesimal character
of the spherical minimal representation $\mu$ \cite[Table 2]{Tamori}.
Spherical uniqueness for split $E_6$ proves the assertion.
\end{proof}

\begin{prop}\label{annihilator}
$\operatorname{Ann}_{\C[c]}(\A/\B)=(c(c-12))$.
\end{prop}
\begin{proof}
By Proposition~\ref{central}, $(c-12)Z\subseteq\Phi(Z(U))$, so
$(c-12)\mathcal E\subseteq\B$. Proposition~\ref{firstlocal}
gives $c\A\subseteq\mathcal E$. Both factors are necessary.
Indeed $\A/\mathcal E$ is nonzero since in $M$ the image of
$\mathcal E$ is $Uv$ and the even $42$ survives modulo $Uv$.
Also $tv\notin\B$. Otherwise $tv=uv$ for some $u\in U$.
Normalize the two quotient maps of Lemma~\ref{deg} so that $v$
maps to a fixed spherical vector in each first factor tensored
with the same nonzero spherical vector $v_\mu$ in $\mu$.
Then $uv=tv$ would force $u v_\mu=18v_\mu$ and
$u v_\mu=-18v_\mu$ simultaneously. Thus $\mathcal E/\B$ is
nonzero as well, proving the annihilator assertion.
\end{proof}

\begin{prop}\label{weakpacket}
The two quotients $L_0,L_1$ of $\Theta_2(\one)$ belong to the
special unipotent weak Arthur packet for $E_6(a_3)$ in the dual
group. Both have Gelfand--Kirillov dimension $21$ and their
annihilator variety is the closure of the orbit $A_2$.
\end{prop}
\begin{proof}
The operator identity in Proposition~\ref{match} applies also to
the nonspherical quotient. Substituting $(a,b)=(1,1)$ in
\eqref{affine} and reflecting successively at $1,6,3,5,4$ gives
\[
 (-2,1,1,1,1,-2)\ \sim\ (1,0,0,1,0,1)=\lambda.
\]
Thus $2\lambda$ has diagram $200202$, that of $E_6(a_3)$.
Its Barbasch--Vogan dual is $A_2$ \cite{Blocks,Cells}. The latter has
even diagram $020000$ and dimension $78-(35+1)=42$.

We give the dimension bound needed to pass from the character
to the weak packet. Put $X_A=\operatorname{Spec}R/(A)$.
Taking symbols in the coinvariants and then compact invariants
gives a surjection
\[
 (R/(A))^{K_1}\longrightarrow\gr M .
\]
Indeed the symbols of $\g_1\Pi$ contain $AR$, and compact
projection is exact. The source is finite over $S(B)$ by the
joint section calculation: modulo $B$ only the constant and
the extra $42$ remain. Thus the induced filtration is good.

We claim that the quotient of $X_A$ by $K_1$ has dimension at
most $21$. Work on the reduced support in the exterior model of
Section~\ref{joint}. The five scalar projections of the even
spinor vanish. Where its degree-two component is nonzero, the
pure spinor is $\alpha\wedge\exp(\beta)$ with
$0\ne\alpha\in\Lambda^2 L$ for a two-plane $L$ and
$\beta\in\Lambda^2(V/L)$. Indeed the degree-zero component
vanishes, and factoring out the lowest wedge leaves the exponential
chart on the quotient. The degree-two equation makes $L$ isotropic,
giving $11+1$ parameters including $\alpha$. Write
$V=L\oplus H\oplus L^*$ with $\dim H=4$, take dual bases
$e_i,f_i$ of $L,L^*$ with $\alpha=e_1e_2$, and suppress wedges.
For
\[
 \beta=s f_1f_2+f_1u+f_2w+\gamma,\qquad
 u,w\in H,\quad\gamma\in\Lambda^2H,
\]
the remaining scalar projections give successively
$s=0$, $\langle u,w\rangle_H=0$, $uw\gamma=0$.
Indeed the coefficients of $f_1f_2$ in $\beta,\beta^2,\beta^3$
are, after the first equation, proportional in the last two
cases to $uw,uw\gamma$, to be contracted on $H$.

Independent $u,w$ give an irreducible family of dimension
$12+7+5=24$. Dependent pairs give at most $12+5+6=23$.
The $K_1$-translates of this open chart cover $C\ne0$, since
the degree-two component is an extreme coefficient of $T\otimes J$.
For $C=0$ only a primitive decomposable four-vector remains,
a cone of dimension $11$. Every component has dimension at least
$29-5=24$ and is $K_1$-stable by connectedness. Hence the support
is irreducible of dimension $24$. The generic stabilizer is finite:
the degree-two component and the symplectic contraction of the
degree-four component are independent for independent $u,w$
(the latter has mixed terms $e_2u-e_1w$ up to sign).
Thus the tensor in $T\otimes J$ has rank at least two, and the
pointwise stabilizer of two independent vectors in $\SO(T)$ is
finite. Invariant functions are constant on these three-dimensional
orbits, proving the bound.

Consequently $\operatorname{GKdim} L_i\le21$. At $\lambda$ the
unique maximal two-sided ideal has associated variety
$\overline{\mathcal O_{A_2}}$ by the special unipotent ideal
theorem \cite{BV}. It contains each annihilator, whose variety
has dimension $2\operatorname{GKdim} L_i$. Equality follows,
and strict dimension drop for properly nested primitive ideals
gives equality of the ideals \cite[Proposition 2.4.1]{BT}.
\end{proof}

\subsection{The Arthur packet of the trivial lift}
Let $\psi:W_{\R}\times\SL_2(\C)\to E_6^{\rm ad}(\C)$ be trivial on
$W_{\R}$, with Arthur $\SL_2$ of type $E_6(a_3)$. Write
$\Pi_\psi$ for its Arthur packet on split $E_6$ in the sense of
\cite{ABV}.

\begin{prop}\label{packet}
$\Pi_\psi=\{L_0,L_1\}$. In particular
$\operatorname{cosoc}\Theta_2(\one)=\bigoplus_{\rho\in\Pi_\psi}\rho$,
with lowest compact types $\one$ and $42$, respectively.
\end{prop}
\begin{proof}
The weak packet of Proposition~\ref{weakpacket} is the union of
the unipotent Arthur packets with this dual orbit. The triple has
centralizer of order two in the adjoint dual group. Hence the two
possible Weil parts are trivial and the nontrivial map from
$W_{\R}/\C^\times$ to this centralizer. The associated Langlands
parameter for $\psi$ is spherical at $\lambda=\omega_1+\omega_4+
\omega_6$. Its Langlands packet is contained in $\Pi_\psi$
\cite{ABV}, so $L_0\in\Pi_\psi$.

\smallskip\noindent\emph{From cells to packets.}
We use the block numbers, cells and dual Weyl words in the
$A_2$ entry of \cite{Cells}. Write $i$ for $s_i$ in a word and
$\mathrm{id}$ for the empty word. Under the simply laced
identification the Cartan involution $\theta$ is the negative
transpose of the dual involution $w^\vee$, hence $-w^\vee$.
Projecting $\lambda$ to the split part gives
$2\nu=(1-\theta)\lambda=(1+w^\vee)\lambda$.
\[
\begin{array}{c|r|cc|c|r|c}
 \text{number}&\text{dual}&\text{cell}&\text{dual cell}&w^\vee&2\nu&\|\nu\|^2\\ \hline
 1171&709&21&11&23423542345&(4,-1,-1,2,-1,4)&33/2\\
 1703&177&21&11&235&(2,0,0,2,0,2)&18\\
 1503&370&26& 5&2345423&(3,-1,-1,3,-1,3)&35/2\\
 1867&22&26& 5&\mathrm{id}&(2,0,0,2,0,2)&18
\end{array}
\]
To compute the last two columns put $I=\{2,3,5\}$,
$\beta=\alpha_4+\sum_{i\in I}\alpha_i$ and $r=s_2s_3s_5$.
The third word is $s_\beta$, by conjugating $s_5$ by $s_2s_3s_4$.
The first is $s_\beta r s_\beta=\prod_{i\in I}s_{\beta-\alpha_i}$,
as one checks on the simple roots. The three roots in this product
are orthogonal. Since $r$ fixes $\lambda$ and $\lambda$ pairs
to one with $\beta$ and each $\beta-\alpha_i$, the four values
of $\lambda-\nu$ are respectively
\[
 \tfrac12\sum_{i\in I}(\beta-\alpha_i),\quad
 0,\quad \tfrac12\beta,\quad 0 .
\]
Subtract their squared norms from $\|\lambda\|^2=18$.
Although $1703$ and $1867$ both have $\nu=\lambda$, only $1867$
has $\theta=-1$. The spherical Langlands quotient comes from the
split Cartan, so $L_0$ must be $1867$.

By \cite[Theorems 27.10 and 27.12]{ABV}, the packet for a
$K^\vee$-orbit in $\mathcal O^\vee\cap\p^\vee$ is characterized
by containment of that orbit in the associated variety of the
dual module, where $\mathcal O^\vee=E_6(a_3)$. We check that
this criterion separates the two pairs of rows.

There are two such orbits for quaternionic $E_6$ \cite{Cells}.
For each choose a normal triple $(e_i,h_i,f_i)$ and let
$\mathfrak q_i=\mathfrak l_i+\mathfrak u_i$ be the $\theta$-stable
parabolic defined by the nonnegative eigenspaces of $h_i$.
At regular integral infinitesimal character $\rho$ take the
cohomologically induced module $A_{\mathfrak q_i}(0)$ from the
trivial Levi representation. Its $\theta$-associated variety is
\[
 \overline{K^\vee(\mathfrak u_i\cap\p^\vee)}
       =\overline{K^\vee e_i}.
\]
Indeed the orbit is even, so $e_i$ is Richardson for $\mathfrak q_i$.
The left side is irreducible, contains $K^\vee e_i$ and lies in
$\overline{\mathcal O^\vee}\cap\p^\vee$, whose dimension is
$\frac12\dim\mathcal O^\vee=33=\dim K^\vee e_i$.

Both modules belong to the large quaternionic block. The smaller
block, dual to $E_{6(-26)}$, has only $E_6,D_5,D_4$ as complex
associated orbits \cite{Blocks}. In the large block exactly two
cells, $5$ and $11$, have complex associated orbit $E_6(a_3)$.
The modules lie in distinct cells since the $\theta$-associated
variety is constant on a cell. Thus both cells are good and none
is missing in \cite[Definition 7.4]{Fern}. By
\cite[Theorem 7.2 and (74)--(77)]{Fern}, dualizing each cell
and translating to $\lambda$ gives a complete packet. Since
$L_0$ is $1867$, the packet $\Pi_\psi$ consists of the two
survivors in cell $26$, dual to cell $5$.

\smallskip\noindent\emph{The lambda norm of the $42$.}
Use $C_4$ coordinates with $(e_i,e_j)=\delta_{ij}/2$.
The $42$ has highest weight $\eta=(1,1,1,1)$, and
$\rho_c=(4,3,2,1)$. It is a lowest type of $L_1$. Indeed
$-1\in\Sp_8$ acts trivially, and among dominant integral
weights of even coordinate sum only $0,\omega_2,2\omega_1$
have smaller $\|\eta+2\rho_c\|$ than $\omega_4$, as one sees
by listing the partitions of size at most four. Every larger
one contains a partition of size four and has strictly larger norm. These three
types are excluded by nonsphericity and the table in
Section~\ref{trivial}.

Choose a chamber containing $\eta+2\rho_c=(9,7,5,3)$ in its
closure, on the side $y_1+y_4\ge y_2+y_3$ of the wall.
The nonzero weights of $\p$ are $\pm e_i\pm e_j$ for $i<j$
and $\pm e_1\pm e_2\pm e_3\pm e_4$, each once. The positive
halves of these two sets contribute respectively $(3,2,1,0)$
and $(3,1,1,1)$ to $\rho_n$. Thus $\rho=\rho_c+\rho_n=(10,6,4,2)$.
Vogan's lowest type formula \cite[(1), (6)]{Dong} gives
\[
 \lambda_a(\eta)=P(\eta+2\rho_c-\rho)
 =P(-1,1,1,1)=\tfrac12(1,1,1,1),
\]
where $P$ is orthogonal projection onto the closed chamber.
Indeed the proposed projection lies in that chamber, and the
difference $\tfrac12(-3,1,1,1)$ is orthogonal to it and pairs
nonpositively with every $y_1\ge y_2\ge y_3\ge y_4\ge0$.
Consequently
\[
 \|\nu\|^2=\|\lambda\|^2-\|\lambda_a(\eta)\|^2
 =18-\tfrac12=\tfrac{35}{2}.
\]
This singles out $1503$, the other member of cell $26$.
Multiplicity one follows from Proposition~\ref{twoheads}.
\end{proof}

\begin{proof}[Conclusion of the proof of Theorem~\ref{howe}]
For every spherical first character $\chi$ there is exactly one
spherical partner, by Propositions~\ref{twoheads} and
\ref{firstlocal}. Its character is $\chi\circ\Phi$ by evaluation
on $v$. Conversely for spherical $\rho$ with nonzero lift,
$\Theta_1(\rho)\otimes\rho^{K_2}$ is generated by the image
of $v$ under $U_1$. Hence the reverse lift has finite length
and all its simple quotients are spherical, each with multiplicity
one since a map is determined by the image of the generator.
By spherical uniqueness on split $E_6$ and \eqref{adjunction},
its partners are precisely the points over its character.
Proposition~\ref{central} identifies only $p_+$ and $p_-$, since
$c,t^2$ determine the points up to sign and the two odd generators
separate the signs everywhere else. Their common partner is $\mu$.

The only nonspherical second partner of a spherical first member
is $L_1$, already accounted for in Section~\ref{trivial}.
All remaining pairs have positive least index on both sides and
are covered by Section~\ref{ping}. This proves the theorem.
\end{proof}

In terms of compact types, for every corresponding pair other
than $(\one,L_1)$ we have
\[
 \min\{j:[\pi:\tau_j]>0\}=\min\{j:[\rho:\sigma_j]>0\}=d,
 \qquad [\pi:\tau_d]=[\rho:\sigma_d].
\]
For $(\one,L_1)$ the set on the second side is empty.

\paragraph{The parameter surface.}
The spherical correspondence in $E_8$ is the normalization map
of an affine plane with two points identified. Indeed $t$ is
integral over the image and belongs to its fraction field.
In particular $\mathbb D(X_0)/\Phi(Z(U))$ is a one-dimensional
vector space represented by the cubic $t$.
The comparison here concerns spherical
theta parameters. We make no assertion about the full distinguished
spectrum of the split symmetric space.

\bigskip
{\small
\noindent Mathematics Department, University of Utah, Salt Lake City, UT 84112\par
\noindent\textit{Email address:}
\href{mailto:gordan.savin@utah.edu}{\texttt{gordan.savin@utah.edu}}\par
}
\end{document}